\documentclass[10pt]{amsart}
\usepackage{graphicx}
\usepackage{tikz}

\usepackage[a4paper, total={6in, 8in}]{geometry}
\usepackage{amsmath,amsthm,thmtools,mathtools,amssymb,color,enumitem}
\usepackage[pagebackref,colorlinks=true,urlcolor=blue,linkcolor=blue,citecolor=blue]{hyperref}
\usepackage[capitalize]{cleveref}
\usepackage{multirow}
\usepackage{array}
\usepackage[normalem]{ulem}

\newcommand{\triplus}{%
  \mathrel{\text{%
    \begin{tikzpicture}[baseline=-0.9ex, line width=0.08ex, scale=0.7]
      \draw (0,0) -- (1.7ex,1ex) -- (1.7ex,-1ex) -- cycle;
      \draw (0,0) -- (1.7ex,0);
      \draw (1.076ex,0.67ex) -- (1.076ex,-0.67ex);
    \end{tikzpicture}%
  }}%
}
\declaretheorem[name = Theorem, numberwithin = section, style = plain]{theorem}

\declaretheorem[name = Corollary, numberlike = theorem, style = plain]{corollary}

\declaretheorem[name = Definition, numberlike = theorem, style = definition]{definition}

\declaretheorem[name = Lemma, numberlike = theorem, style = plain]{lemma}

\declaretheorem[name = Proposition, numberlike = theorem, style = plain]{proposition}
\declaretheorem[name = Remark, numberlike = theorem, style = definition]{remark}
\declaretheorem[name = Question, numberlike = theorem, style = definition]{question}

\newcommand{\N}{\mathbb{N}}
\newcommand{\Z}{\mathbb{Z}}

\renewcommand{\d}{\,\mathrm{d}}

\DeclarePairedDelimiter{\abs}{\lvert}{\rvert}
\definecolor{bblue}{RGB}{0,0,200}
\definecolor{ggreen}{RGB}{0,200,0}
\definecolor{rred}{RGB}{150,0,70}
\definecolor{yyellow}{RGB}{250,210,0}

\newcommand{\eps}{\varepsilon}

\title{Growth rates for infinite sumsets in sets with positive density}
\author{Joel Moreira and Leo Versteegen}
\address[Leo Versteegen]{University of Warwick, Coventry, UK}
\address[Joel Moreira]{University of Warwick, Coventry, UK}		 \email{joel.moreira@warwick.ac.uk}
\date{}
\begin{document}
\begin{abstract}
    A theorem of Richter, Robertson and the first author states that every set $A$ of positive upper density contains a sumset $B+C$ where $B,C\subset\N$ are infinite.
    We address the natural question of whether this result can be strengthened by imposing growth rate conditions on the summands $B$ and $C$ and consider several variants of this question.

    Among other things we show that for any $H:\N\to\N$ with $H(N)\to\infty$ there exists a syndetic set $A\subset\N$ such that whenever $A\supset B+C$ and $|B|\geq2$, then $|C\cap[N]|\leq H(N)$ infinitely often.
    In the opposite direction, we show that for any $H:\N\to\N$ with $H(N)/N\to0$ and any set $A\subset\N$ with $\bar d(A)>0$ there exists a sumset $B_1+B_2$ contained in $A$ with both summands satisfying $|B_i\cap[N]|\geq H(N)$ infinitely often.
\end{abstract}

\maketitle
\tableofcontents
\section{Introduction}

The presence of infinite sumsets in large subsets of $\N$ was established in \cite{Moreira_Richter_Robertson19}.
\begin{theorem}[{\cite[Theorem 1.2]{Moreira_Richter_Robertson19}}]\label{thm_MRR}
    Any set $A\subset\N$ whose upper Banach density
$$d^*(A):=\lim_{N\to\infty}\sup_{M\in\N}\frac1N\big|A\cap\{M+1,\dots,M+N\}\big|$$
is positive contains a sumset
$$B+C:=\{b+c:b\in B,c\in C\}$$
where $B,C\subset\N$ are infinite sets.
\end{theorem}
An example of Host \cite[Proposition 2]{Host19} shows that, in general, one may be forced to choose $B$ and $C$ with $d^*(B)=d^*(C)=0$.
This raises the natural question of whether any growth rates on the sizes of $B\cap[N]$ and $C\cap[N]$ can be imposed (where, as usual, we denote $[N]:=\{1,\dots,N\}$).
In \cite{KMRR3}, a precise version of this question was formulated.
\begin{question}[{\cite[Question 4.9]{KMRR3}}]\label{question_KMRR}
Given $\delta\in(0,1)$, is there a growth function $H:\N\to\N$ such that any set $A\subset\N$ whose lower density
$$\underline{d}(A):=\liminf_{N\to\infty}\frac1N\big|A\cap[N]\big|$$
is at least $\delta$ contains a sumset $B+C$ where $B,C\subset\N$ satisfy
\begin{equation}
    \label{eq_question_KMRR}\liminf_{N\to\infty}\min\left(\frac{|B\cap[N]|}{H(N)},\frac{|C\cap[N]|}{H(N)}\right)>0?
\end{equation}
\end{question}
While \cref{question_KMRR} was the original motivation for the current work, it has since been answered in the negative in \cite{HernandezHetzel26+} in a rather strong sense.
Indeed, \cite[Theorem A 2.]{HernandezHetzel26+} states that for any growth function $H:\N\to\N$ such that $H(N)\to\infty$, there exists a set $A\subset\N$ with $\underline{d}(A)=1$ which does not contain a sumset $B+C$ satisfying \eqref{eq_question_KMRR}.

Our first result also gives a negative answer to \cref{question_KMRR} in a strong sense but in a different direction.
Recall that a set $A\subset\N$ is \emph{syndetic} if it has bounded gaps, in the sense that $A\cup(A-1)\cup\cdots\cup(A-m)=\N$.
The smallest $m$ with this property will be called the \emph{maximal gap} (sometimes called the \emph{syndeticity constant}) of $A$, and we say that $A$ is $m$-syndetic.
A set is syndetic if and only if its \emph{lower Banach density}
$$d_*(A):=\lim_{N\to\infty}\inf_{M\in\N}\frac1N\big|A\cap\{M+1,\dots,M+N\}\big|$$
is positive.

\begin{theorem}\label{thm:liminf}
    For every function $H\colon \N\rightarrow \N$ such that $H(N)\rightarrow \infty$ there exists a syndetic set $A$ with maximal gap $2$ and $d_*(A)=1/2$, such that whenever $B+C\subset A$, for sets $B,C\subset\N$ and $|B|=2$,
    \begin{equation}\label{eq_syndeticcounterexample}
        \liminf_{N\rightarrow \infty} \frac{\abs{C\cap [N]}}{H(N)} = 0.
    \end{equation}
\end{theorem}
In view of \cref{thm:liminf}, we next explore possible growth rates for $B$ and $C$ by bounding the size of $\abs{C\cap [N]}$ by $H(N)$ only infinitely often (and not for every sufficiently large $N$).
In other words, we replace the $\liminf$ in \eqref{eq_syndeticcounterexample} with a $\limsup$.
It turns out that in this regime we can obtain full sumsets $B+C$ with both $|B\cap[N]|$ and $|C\cap[N]|$ growing faster than any sub-linear function.

\begin{theorem}\label{thm:full_B_plus_C}
    For every function $H\colon \N\rightarrow \N$ such that $\lim_{N\rightarrow \infty} H(N)/N=0$ and every set $A\subset \N$ whose upper density
    $$\bar d(A):=\limsup_{N\rightarrow \infty} \frac{\abs{A\cap [N]}}{N}$$ is positive, there exist sets $B, C\subset \N$ such that
    \begin{equation*}
        B+C \subset A
    \end{equation*}
    and for each $X\in \{B,C\}$ we have
    \begin{equation}\label{eq_B+Climsup}
        \limsup_{N\rightarrow \infty} \frac{\abs{X\cap [N]}}{H(N)} > 0.
    \end{equation}
\end{theorem}
In \cref{thm_fullB+CFolner} below we prove a stronger version of \cref{thm:full_B_plus_C} that applies whenever $d^*(A)>0$ and hence contains \cref{thm_MRR} as a special case.

An immediate next question is whether
not only both $B$ and $C$ satisfy \eqref{eq_B+Climsup} individually, but at the same scales.
The next result shows that this is not possible, in a strong sense.

\begin{theorem}\label{thm_mininsidebad}
For any function $H:\N\to\N$ such that $H(N)\to\infty$, there exists a set $A\subset\N$ with $\bar d(A)>0$ and such that for any $B,C\subset\N$ with $B+C\subset A$ we have
    $$\lim_{N\to\infty}\min\left(\frac{|B\cap[N]|}{H(N)},\frac{|C\cap[N]|}{H(N)}\right)=0.$$
\end{theorem}

A folklore fact in this area, that does not seem to be recorded in the literature, is that an intersectivity lemma of Bergelson \cite[Theorem 2.2]{Bergelson85} implies a weaker version of \cref{thm_MRR}, which states that a set $A\subset\N$ with $d^*(A)>0$ contains a \emph{restricted sumset}
$$B\triplus C:=\{b+c:b\in B,c\in C, b<c\}$$%
for infinite sets $B,C\subset\N$.
This idea was used explicitly by Tao and Ziegler \cite{Tao_Zielger23+} to show that the primes contain a restricted sumset $B\triplus C$ with $B,C\subset\N$ infinite (whether the primes contain a full sumset $B+C$ is currently unknown, although a conditional proof was derived by Granville \cite{Granville90}; see also \cite[Section 4.1]{KMRR3}).

This folklore argument can be adapted to show that a version of \cref{thm_mininsidebad} for restricted sumsets $B\triplus C$ fails (in a strong sense) and in fact we obtain the following.

\begin{theorem}\label{thm:B_less_than_C2}
    For every function $H\colon \N\rightarrow \N$ such that $H(N)\to\infty$ but $H(N)/N\to0$ as $N\to\infty$, and every set $A\subset \N$ with $\bar d(A) > 0$, there exist sets $B, C\subset \N$ such that $B\triplus C\subset A$ and

    \begin{equation}\label{eq_thm:B_less_than_C3}
        \limsup_{N\rightarrow \infty}\min\left( \frac{\abs{B\cap [N]}}{N},\frac{\abs{C\cap [N]}}{H(N)}\right) > 0.
    \end{equation}
\end{theorem}

We note that in \eqref{eq_thm:B_less_than_C3} it is not possible to get linear growth on $|C\cap[N]|$, regardless of the growth of $|B\cap[N]|$.
Namely, by modifying Host's example from \cite{Host19} we establish the following.

\begin{proposition}\label{prop_Hostsexample}
    There exist syndetic sets $A\subset\N$ which do not contain $\{b+c:b\in B, c\in C, b < c\}$ where $B\subset\N$ is infinite and $C\subset\N$ has positive upper Banach density.
\end{proposition}

\cref{thm_MRR} was strengthened in \cite{KMRR,KMRR2}, where it is shown that for any set $A$ with $d^*(A)>0$  there exists $t\in\{0,1\}$ such that $A-t$ contains a restricted sumset
$$B\oplus B:=\{b+b':b,b'\in B,b\neq b'\}.$$
Note that, in view of \cref{thm_mininsidebad}, it is not possible to request that $|B\cap[N]|$ grows faster than any given growth function $H:\N\to\N$ that tends to $\infty$.

Theorems \ref{thm:liminf}, \ref{thm:full_B_plus_C} and \ref{thm:B_less_than_C2} together paint a full picture as to what kind of growth conditions can (or cannot) be imposed on infinite configurations of the forms $B\oplus B+t$, $B+C$ and $B\triplus C$ that are to be found in arbitrary sets $A\subset\N$ with $d^*(A)>0$ (or $\bar d(A)>0$).
However, there are still unanswered questions when one looks instead at syndetic sets, i.e. those $A\subset\N$ with $d_*(A)>0$.
In this regime we present some evidence that there may be a growth rate threshold strictly between constant and linear growth and potentially around $H(n)=\log(n)$.

\begin{theorem}\label{thm_randomexample}
    There exists a $2$-syndetic set $A\subset\N$ with $d_*(A)=1/2$ such that
    \begin{enumerate}
        \item Whenever $B\oplus B+t\subset A$ for some $B\subset\N$ and $t\in\Z$, then
        $\displaystyle \limsup_{N\to\infty}\frac{|B\cap[N]|}{\log N}<\infty$.
        \item Whenever $B+C\subset A$ for some $B, C\subset\N$, then
        $\displaystyle \limsup_{N\to\infty} \min\left(\frac{|B\cap[N]|}{\log^2 N},\frac{|C\cap[N]|}{\log^2 N}\right) <\infty.$
    \end{enumerate}
\end{theorem}

We remark that \Cref{thm_randomexample} and the set $A$ constructed in it are related to the finitary version of \Cref{question_KMRR} that was also posed in \cite{KMRR3}. In this version, one considers, for parameters $\delta\in (0,1)$ and $N\in \N$, the largest integer $\phi_\delta(N)$ such that for every set $A\subset [N]$ of size at least $\delta N$, there exists $B, C\subset \N$ of size $\phi_{\delta}(N)$ such that $B+C\subset A$. Conjecture 4.10 from \cite{KMRR3} purports that $\phi_\delta(N)=\Theta_\delta(\log N)$. The lower bound $\phi_\delta(N)\geq \log N/\log(1/\delta)$ was recently shown in \cite{HernandezHetzel26+} while the upper bound $\phi_\delta(N)\leq (3+o(1))\log N/\log(1/\delta)$ was demonstrated in \cite{DahiaMarcianoSouza26+} shortly thereafter, thus establishing the conjecture in full.

The upper bound obtained in \cite{DahiaMarcianoSouza26+} is shown to occur for a random set with high probability, which allows one to also construct a set $A\subset \N$ with lower density $\underline{d}(A)=\delta$ such that for any $B, C\subset \N$ with $B+C\subset A$, we must have $\min(|B\cap [N]|, |C\cap [N]|)=O(\log(N))$.
While this is a stronger bound on the growth of $B$ and $C$ than the second item of \Cref{thm_randomexample}, we do not know whether it is possible to modify the arguments in \cite{DahiaMarcianoSouza26+} to obtain a syndetic set.
This limit version of the construction from \cite{DahiaMarcianoSouza26+} should also be compared to the set $A$ in \Cref{thm_mininsidebad}. Whereas the latter allows asymptotically even stronger bounds on the growth of $B$ and $C$, it does not have positive lower density.

As some (admittedly weak) complement to \cref{thm_randomexample}, we also obtained the following result.
\begin{theorem}\label{thm_syndeticB+B}
    If $A\subset\N$ is syndetic and $H(N)=o(\log N)$, then there exist $B\subset\N$ and $t,t'\in\N$ such that $B\oplus B\subset (A-t)\cup(A-t')$ and
    $$\limsup_{N\to\infty}\frac{|B\cap[N]|}{H(N)}>0.$$
\end{theorem}

We remark that \Cref{thm_syndeticB+B} is nearly best possible as far as the requirement $H(N)=o(\log N)$ is concerned. Indeed, it is straightforward to replace the 2-syndetic set $A$ in \Cref{thm_randomexample} by a 4-syndetic set such that the bound on $|B\cap [N]|=O(\log N)$ holds even if we only assume that $B\oplus B$ is contained in the union of two translates of $A$.
Thus in this case we have a genuinely intermediate growth version of an infinite sumset result, as opposed to the ``all-or-nothing'' bounds we have seen in most results of this article.

\subsection*{Acknowledgements}
We thank Rigoberto Zelada who noticed that our original version of \cref{thm:B_less_than_C2} could be strengthened to its current form (while also simplifying the proof).
The authors were supported by the EPSRC Frontier Research Guarantee grant EP/Y014030/1.

\subsection*{AI disclaimer}
No generative AI was used in the preparation of this manuscript, which took place mostly in the first half of 2026.
A final draft was fed into Copilot, which led to the correction of several typos but no other changes.

\section{Proof of \texorpdfstring{\cref{thm:liminf}}{Theorem \ref{thm:liminf}}}

In this section, we prove \Cref{thm:liminf} by constructing a 2-syndetic set that does not contain two translates of a set whose elements can be bounded by an arbitrary growth function.

\begin{proof}[Proof of \Cref{thm:liminf}]
    Let $H\colon \N\rightarrow \N$ be a function such that $H\rightarrow \infty$.
    Let $A_1=2\N$ and for each $p\geq2$ let
    \begin{equation*}
        A_p:=2^{p}\Z+\bigg(\Big(2\N\cap\big[0,2^{p-1}\big)\Big)\cup\Big((2\N+1)\cap\big[2^{p-1},2^{p}\big)\Big)\bigg).
    \end{equation*}
    Each $A_p$ has the useful property that its difference set $A_p-A_p$ does not contain any integers that are equal to $2^{p-1}$ mod $2^{p}$.
    We will construct $A$ as the concatenation of blocks taken from $A_p$ for different $p$. To determine the order in which blocks are taken for different $p$, let $\phi:\N\to\N$ be such that each level set $\{m\in\N:\phi(m)=p\}$ is infinite for all $p\in\N$.
    Next, we fix a sequence of even integers $(t_m)_{m\in \N}$ such that $t_1=0$ and $H(t_{m+1})>mt_m$ for all $m\geq0$. Finally, we define
    \begin{equation*}
        A\coloneq \bigcup_{m \in \N} \big(A_{\phi(m)} \cap [t_m, t_{m+1})\big).
    \end{equation*}
    Note that the set $A$ is 2-syndetic because for all $p, n\in \N_0$, the set $A_p$ contains either $2n$ or $2n+1$, and each pair $\{2n, 2n+1\}$ is contained in one of the intervals $[t_m, t_{m+1})$.

    Now let $b_1<b_2$ be two positive integers. We will complete the proof by showing that
    \begin{equation}\label{eq_conclusion_proof_thm}
        \liminf_{N \rightarrow \infty} \frac{\abs{(A-b_1)\cap (A-b_2) \cap [N]}}{H(N)} = 0.
    \end{equation}
    Let $\Delta = b_2-b_1$ and let $p$ be the largest integer such that $2^{p-1}|\Delta$.
    Let $m\in\N$ be such that $\phi(m)=p$ and
    consider the set $S=A\cap [t_m, t_{m+1})\subset A_{p}$. Note that
    \begin{equation*}
        (A-b_1)\ \cap\  (A-b_2)\  \cap\  [0, t_{m+1}) \quad\subset\quad [0,t_m)\ \cup\ \big((S-b_1)\ \cap\  (S-b_2)\big) \ \cup \ (t_{m+1}-b_2,t_{m+1})
    \end{equation*}
    However, $(S-b_1)\cap (S-b_2)$ is empty because otherwise we would have $\Delta=b_2-b_1\in S-S$, which cannot be since $\Delta \equiv 2^{p-1}$ mod $2^p$, and $S\subset A_p$. Therefore, we obtain the bound
    \begin{equation*}
        \frac{\abs{(A-b_1)\cap (A-b_2)\cap [0, t_{m+1})}}{H(t_{m+1})} \leq \frac{t_m+b_2}{H(t_{m+1})}.
    \end{equation*}
    Since $t_m/H(t_{m+1})\to 0$, and there are infinitely many $m$ with $\phi(m)=p$, we conclude that \eqref{eq_conclusion_proof_thm} holds, concluding the proof.
\end{proof}

\section{Proof of \texorpdfstring{\cref{thm:full_B_plus_C}}{Theorem \ref{thm:full_B_plus_C}}}
In this section, we prove \cref{thm:full_B_plus_C}.
In fact we establish a somewhat more flexible statement that holds for arbitrary F\o lner sequences.
Recall that a \emph{F\o lner sequence} is a sequence $\Phi=(\Phi_N)_{N\in\N}$ of finite subsets of $\N$ such that $|(\Phi_N+x)\cap\Phi_N|/|\Phi_N|\to1$ for every fixed $x\in\N$.
The most basic example of a F\o lner sequence is the sequence $([1,N])_{N\in\N}$.

Given a F\o lner sequence $\Phi$ and a set $A\subset\N$ we denote by
$$\bar d_\Phi(A):=\limsup_{N\to\infty}\frac{|A\cap\Phi_N|}{|\Phi_N|}$$
    the \emph{upper density of $A$ with respect to $\Phi$}.
    When the limit exists, we call it the \emph{density of $A$ with respect to $\Phi$} denote it by $d_\Phi(A)$.
\begin{definition}
    Let $H:\N\to\N$ and let $\Phi$ be a F\o lner sequence.
    We say that a set $A\subset\N$ is \emph{$H$-large along $\Phi$} if
    $$\lim_{N\to\infty}\frac{|A\cap\Phi_N|}{H(|\Phi_N|)}>0.$$
    In particular, the limit must exist.
\end{definition}
For instance, a set $A$ has positive upper density if and only if it is $H$-large for $H(N)=N$ along some F\o lner subsequence of $([1,N])_{N\in\N}$.

Here is the main theorem of this section, which contains  \cref{thm:full_B_plus_C} as a special case.
\begin{theorem}\label{thm_fullB+CFolner}
    For every function $H\colon \N\rightarrow \N$ such that $\lim_{n\rightarrow \infty} H(n)/n=0$ and every set $A\subset \N$ with $\overline{d}_\Phi(A) > 0$ for a F\o lner sequence $\Phi$, there exist sets $B, C\subset \N$ such that
    \begin{equation*}
        B+C \subset A
    \end{equation*}
    and both $B$ and $C$ are $H$-large along a subsequence of $\Phi$.
\end{theorem}
To be clear, the subsequence of $\Phi$ along which $B$ is $H$-large may be different from the subsequence of $\Phi$ along which $C$ is $H$-large.

\begin{lemma}[Variant of Bergelson's intersectivity lemma]\label{lemma_largeintersectivity}
   Let $H:\N\to\N$ and $\Phi$ be a F\o lner sequence.
   Let $B\subset\N$ be $H$-large along $\Phi$, let $(X,\mu)$ be a probability space and, for each $b\in B$ let $E_b\subset X$ be such that $\inf_{b\in B}\mu(E_b):=\eps>0$.
   Then there exists a subsequence $\Psi$ of $\Phi$ and a subset $C\subset B$ which is $H$-large along $\Psi$ and such that for any finite subset $F\subset C$,
   $$\mu\left(\bigcap_{c\in F}E_c\right)>0.$$
\end{lemma}
\begin{proof}
Let $\delta:=\lim |\Phi_N\cap B|/H(|\Phi_N|)$, noting that $\delta>0$.
    For each $N\in\N$ let $f_N(x):=\frac1{H(|\Phi_N|)}\sum_{b\in\Phi_N\cap B}1_{E_b}(x)$, and let $f(x)=\limsup_{N\to\infty}f_N(x)$.
    Note that $\|f_N\|_\infty\leq |\Phi_N\cap B|/H(|\Phi_N|)\to\delta$, so in particular $\|f_N\|_\infty$ is uniformly bounded.
    By Fatou's lemma,
    $$\int_Xf\d\mu    \geq    \limsup_{N\to\infty}\int_Xf_N\d\mu    =     \limsup_{N\to\infty}\frac1{H(|\Phi_N|)}\sum_{b\in\Phi_N\cap B}\mu(E_b)
    \geq
    \eps\delta>0.$$
    Let ${\mathcal F}=\{F\subset B:|F|<\infty, \mu\left(\bigcap_{c\in F}E_c\right)=0\}$.
    Since ${\mathcal F}$ is countable, the union $Y=\bigcup_{F\in {\mathcal F}}\left(\bigcap_{c\in F}E_c\right)$ has $\mu(Y)=0$.
    Therefore there exists $x\in X\setminus Y$ for which $f(x)>0$, and for such $x$ the set $C:=\{c\in B:x\in E_c\}$ satisfies the conclusion.
\end{proof}

We will need the following version of Furstenberg's correspondence principle, which does not seem to appear in the literature in this form, so for completeness we provide a proof.
\begin{lemma}\label{lemma_correspondencecountable}
    Let $A_1,A_2,\dots$ be subsets of $\N$ and let $\Phi$ be a F\o lner sequence.
    Then there exists a subsequence $\Psi$ of $\Phi$, a compact metric space $X$, a
    Borel probability measure $\mu$ on $X$ and clopen sets $E_1, E_2,\dots$ in $X$ such that for any finite $F\subset\N$
    \begin{equation}\label{eq_lemma_correspondencecountable}
        \mu\left(\bigcap_{m\in F}E_m\right)=d_\Psi\left(\bigcap_{m\in F}A_m\right).
    \end{equation}
\end{lemma}
\begin{proof}
    Given $A_1,A_2,\dots$ we use \cite[Lemma 3.26]{Moreira_Richter_Robertson19} to get a compact metric space $X$, a continuous map $T:X\to X$, a point $x\in X$ with a dense orbit in $X$ under $T$, and continuous functions $g_m\in C(X)$ with $g_m(T^nx)=1_{A_m}(n)$ for every $m,n\in\N$.
    Since the orbit of $x$ is dense and $1_{A_i}$ only takes the values $0$ and $1$, it follows that each $g_m$ is the indicator function of a set $E_m$; since $g_m$ is continuous, $E_m$ must be clopen.
    The sequence of Borel probability measures
    \[\mu_N:=\frac1{|\Phi_N|}\sum_{n\in\Phi_N}\delta_{T^nx}\]
    must have an accumulation point in the weak$^*$ topology, in view of the Banach-Alaoglu theorem.
    Therefore $\mu_{N_k}\to\mu$ for some Borel probability measure $\mu$ on $X$ and some increasing sequence $(N_k)$.
    The F\o lner property implies that $\mu$ is $T$-invariant.

    Let $\Psi_k=\Phi_{N_k}$.
    Continuity of $g_m$ implies that for every finite set $F\subset\N$,
    \[\mu\left(\bigcap_{m\in F}E_m\right)
    =
    \lim_{k\to\infty}\int_X\prod_{m\in F}g_m\d\mu_{N_k}
    =
    \lim_{k\to\infty}\frac1{|\Psi_k|}\sum_{n\in\Psi_k}\prod_{m\in F}1_{A_m}(n)
    =
    d_\Psi\left(\bigcap_{m\in F}A_m\right)\]
\end{proof}

Combining \cref{lemma_largeintersectivity} and \cref{lemma_correspondencecountable} we obtain the following.
\begin{corollary}\label{cor_intersectivityinN}
    Let $H:\N\to\N$, let $B\subset\N$ be $H$-large and, for each $b\in B$ let $A_b\subset\N$.
    Suppose there exist a F\o lner sequence $\Phi$ and $\epsilon>0$ such that $d_\Phi(A_b)\geq\epsilon$ for every $b\in B$.
    Then there exists a subsequence $\Psi$ of $\Phi$ and a subset $C\subset B$ which is $H$-large along $\Psi$ and such that for any finite subset $F\subset C$,
    \[d_\Psi\left(\bigcap_{c\in F}A_c\right)>0.\]
\end{corollary}

The main ingredient in the proof of \cref{thm:full_B_plus_C} is the following theorem, which was essentially proved in \cite{Moreira_Richter_Robertson19}.
\begin{theorem}\label{thm_MRRinput}
    Let $A\subset\N$ have $\bar d_\Phi(A)>0$ for a F\o lner sequence $\Phi$.
    Then for every $\eps<(\bar d_\Phi(A))^2$ there exists $L\subset\N$ and a subsequence $\Psi$ of $\Phi$ such that for every finite set $F\subset L$,
    $$\overline{d}_\Psi\left(\bigcap_{\ell\in F}(A-\ell)\cap\left\{m\in\N:d_\Psi\big((A-m)\cap L\big)>\eps\right\}\right)>0.$$
\end{theorem}
\begin{proof}
    This follows from \cite[Theorem 2.6]{Moreira_Richter_Robertson19}, combined with the additional information that the ultrafilter $p$ in that theorem is an essential ultrafilter (we refer the reader to \cite{Moreira_Richter_Robertson19} for the relevant definitions).

    Indeed, given $A$ with $\bar d_\Phi(A)>0$, we can find a subsequence $\Psi$ of $\Phi$ for which $d_\Psi(A)$ exists and equals $\bar d_\Phi(A)$.
    Given $\epsilon<(d_\Psi(A))^2$, \cite[Theorem 2.6]{Moreira_Richter_Robertson19} yields an ultrafilter $p\in\beta\N$ such that, after replacing $\Psi$ with a subsequence,
    \[\lim_{m\to p}d_\Psi\big((A-m)\cap(A-p)\big)\geq\epsilon.\]
    The proof of \cite[Theorem 2.6]{Moreira_Richter_Robertson19} relies on \cite[Theorem 4.1]{Moreira_Richter_Robertson19} to choose $p$.
    This means that $p$ satisfies condition U1 from \cite[Theorem 4.1]{Moreira_Richter_Robertson19} which states that $p$ is an ``essential'' ultrafilter, meaning that any $E\in p$ has $\bar d_\Psi(E)>0$.

    Let $L=A-p:=\{\ell\in\N:A-\ell\in p\}$. For any finite set $F\subset L$ we have $\bigcap_{\ell\in F}(A-\ell)\cap\left\{m\in\N:d_\Psi\big((A-m)\cap L\big)>\eps\right\}\in p$, and as $p$ is essential, this intersection has positive upper density with respect to $\Psi$, finishing the proof.
\end{proof}

We are ready to prove \cref{thm_fullB+CFolner}.

\begin{proof}[Proof of \cref{thm_fullB+CFolner}]
    Use \cref{thm_MRRinput} with any $\eps<(\bar d_\Phi(A))^2$ and let $L$ and $\Psi$ be given.
    Let
    $$D_0:=\Big\{m\in\N:d_\Psi\big((A-m)\cap L\big)>\eps\Big\}.$$
   Enumerate $L=\{\ell_1<\ell_2<\cdots\}$ and, for each $i\in\N$, set
   \[A_i:=(A-\ell_1)\cap\cdots\cap(A-\ell_i).\]
   According to \cref{thm_MRRinput}, for every $i\in\N$ the intersection $D_0\cap A_i$
   has positive upper density.
   On the other hand the infinite intersection $A_\infty$ may be empty.
   The first step is to extract from $D_0$ an $H$-large subset $D_1$ such that, for each $i\in\N$, all but finitely many elements of $D_1$ are in $A_i$.

    Claim : After replacing $\Psi$ with a subsequence, there exists $D_1\subset D_0$ such that $D_1$ is $H$-large along $\Psi$ and
    \begin{equation}\label{eq_claim1}
        \forall i\in\N,\qquad \left|D_1\setminus A_i\right|<\infty.
    \end{equation}
    \begin{proof}
        After passing to a subsequence we may assume that
        \[\frac1{H(|\Psi_N|)}\big|(\Psi_1\cup\cdots\cup\Psi_{N-1})\cap\Psi_N\big|\to0.\]

         Since $\bar d_\Psi(A_i\cap D_0)>0$, find $N_i$ such that
         $|A_i\cap D_0\cap\Psi_{N_i}|>H(|\Psi_{N_i}|)$ and take a subset
         \[F_i\subset A_i\cap D_0\cap\Psi_{N_i}\] with $|F_i|=H(|\Psi_{N_i}|)(1+o_{i\to\infty}(1))$.
        Then the set $D_1:=\bigcup_{i\in\N} F_i$
        is $H$-large along the F\o lner sequence $(\Psi_{N_i})_{i\in\N}$ and for each $i$ we have $D_1\setminus A_i\subset\Psi_1\cup\cdots\cup\Psi_{N_i-1}$ which is finite.
        \end{proof}

Next we use \cref{cor_intersectivityinN} to, after replacing $\Psi$ with a further subsequence, find $D_2\subset D_1$ such that $D_2$ is $H$-large along $\Psi$ and

    \begin{equation}\label{eq_proof_claim2}
        \forall t\in\N,\qquad d_\Psi\left(\bigcap_{m\in D_2\cap[t]}(A-m)\cap L\right)>0.
    \end{equation}

Fix $0<\delta<\lim_{N\to\infty}|D_2\cap\Psi_N|/H(|\Psi_N|)$.
Now pick $N_1\in\N$ such that $|D_2\cap\Psi_{N_1}|>\delta H\big(|\Psi_{N_1}|\big)$ and set $C_1:=D_2\cap\Psi_{N_1}$.

For each $i\in\N$ using \eqref{eq_proof_claim2} and $C_i\subset D_2$ we choose $N_{2i}$ sufficiently large so that
\begin{equation*}
    \left|\bigcap_{m\in C_i}(A-m)\cap L\cap\Psi_{N_{2i}}\right|>\delta H(|\Psi_{N_{2i}}|).
\end{equation*}
Then, set $B_i:=B_{i-1}\cup \bigcap_{m\in C_i}(A-m)\cap L\cap\Psi_{N_{2i}}$.
Using that $D_2$ is $H$-large along $\Psi$ and \eqref{eq_claim1}, we then find $N_{2i+1}$ sufficiently large so that
\begin{equation*}
\left|D_2\cap\Psi_{N_{2i+1}}\cap \bigcap_{\ell\in B_i}(A-\ell)\right|>\delta H\big(|\Psi_{N_{2i+1}}|\big),
\end{equation*}
and set $C_{i+1}:=C_i\cup \big(D_2\cap\Psi_{N_{2i+1}}\cap \bigcap_{\ell\in B_i}(A-\ell)\big)$.

Taking $B=\bigcup B_i$ and $C=\bigcup C_i$, the construction implies that $B+C\subset A$ and that $B$ is $H$-large along the sequence $(\Psi_{N_{2i}})_{i\in\N}$ while $C$ is $H$-large along $(\Psi_{N_{2i-1}})_{i\in\N}$.

\end{proof}

\section{Proof of \texorpdfstring{\cref{thm_mininsidebad}}{Theorem \ref{thm_mininsidebad}}}
In this section, we prove \Cref{thm_mininsidebad} by constructing sets $A$ such that any $B$ and $C$ with $B+C\subset A$ must have the property that elements of $B$ and $C$ cannot have the same order of magnitude.
\begin{proof}[Proof of \Cref{thm_mininsidebad}]
Given $H:\N\to\N$ satisfying $H(N)\to\infty$, let $a_1=1$ and, for $n\geq2$, let $a_n$ be an even integer larger than $2a_{n-1}$ and such that $H(N)>2a_{n-1}^2$ for every $N\geq a_n$.
Take
\begin{equation*}
    A:=\bigcup_{n\in\N}\left[a_n,\tfrac32a_n\right],
\end{equation*}
noting that $\bar d(A)\geq1/3>0$.
Let $B,C\subset\N$ be infinite sets with $B+C\subset A$, and define $b_1=\min B$ and $c_1=\min C$. Note that
\begin{align*}
  B\subset\bigcup_{n\in\N}\left[a_n-c_1,\tfrac32a_n-c_1\right]&&\text{and} && C\subset \bigcup_{n\in\N}\left[a_n-b_1,\tfrac32a_n-b_1\right].
\end{align*}
If for some $n\in\N$ there exists $b\in B\cap \left[a_n-c_1,\tfrac32a_n-c_1\right]$ and $c\in C\cap\left[a_n-b_1,\tfrac32a_n-b_1\right]$, then
\begin{equation*}
    b+c\in A\cap\left[2a_n-b_1-c_1,3a_n-b_1-c_1\right].
\end{equation*}
This implies that either $2a_n-b_1-c_1<\tfrac32a_n$, or that $3a_n-b_1-c_1>a_{n+1}$, which only happens for finitely many $n$.
Let $m_1$ be the maximum value of $n$ for which both $B\cap \left[a_n-c_1,\tfrac32a_n-c_1\right]\neq\emptyset$ and $C\cap\left[a_n-b_1,\tfrac32a_n-b_1\right]\neq\emptyset$ (setting $m_1=0$ if no $n$ satisfies that property).

Now
let $\eps>0$ be arbitrary and suppose that there exists $N\in\N$ arbitrarily large satisfying $|B\cap[N]|\geq\eps H(N)$.
Let $N$ be any such integer $N$ that is sufficiently large to satisfy $\eps H(N)/2 > b_1+c_1$ and so that $m:=\max\{n:a_n<N\}$ satisfies $m>m_1$ and $a_{m-1}>2/\eps$.
By choice of the sequence $(a_n)_{n\in \N}$, we have $\tfrac32a_{m-1}<H(N)/a_{m-1}<\eps H(N)/2<\eps H(N)-c_1$, so $B$ must contain some element in $\left[a_m-c_1,\tfrac32a_m-c_1\right]$ and hence $C$ does not contain any element in $\left[a_m-b_1,\tfrac32a_m-b_1\right]$.
It follows that $C\cap[N] \subset [1,\tfrac32a_{m-1}] \cup [a_{m+1}-b_1, a_{m+1}]$ and hence $|C\cap[N]|<\tfrac32a_{m-1}<H(N)\eps$.
We conclude that
\begin{equation*}
\limsup_{N\to\infty}\frac1{H(N)}\min\big(\big|B\cap[N]\big|,\big|C\cap[N]\big|\big)<\eps.
\end{equation*}

Since $\eps>0$ was arbitrary, this finishes the proof.
\end{proof}
\begin{remark}\label{remark_density1/2optimal}
  This proof can be modified to produce an example with $\bar d(A)$ arbitrarily close to $1/2$. We do not know if this is optimal, or whether there are examples with $\underline{d}(A)>0$.
\end{remark}

\section{Proof of \texorpdfstring{\cref{thm:B_less_than_C2}}{Theorem \ref{thm:B_less_than_C2}}}

In this section we prove \cref{thm:B_less_than_C2}.
We start by recalling Bergelson's intersectivity lemma.
\begin{lemma}[{\cite[Theorem 2.2]{Bergelson85}}]\label{lemma_Bergelsonintersectivityoriginal}
    Let $A\subset\N$ have $\bar d(A)>0$.
    Then there exists $L\subset\N$ whose natural density
    \[d(L):=\lim_{N\to\infty}\frac{|L\cap[N]|}N\]
    exists and satisfies $d(L)\geq\bar d(A)$, and for every finite subset $F\subset L$, we have
    \begin{equation*}\label{eq_lemma_Bergelsonintersectivityoriginal}
        \bar d\left(\bigcap_{\ell\in F}A-\ell\right)>0
    \end{equation*}
\end{lemma}

\begin{proof}[Proof of {\cref{thm:B_less_than_C2}}]
Given $A\subset\N$ with $\bar d(A)>0$, use \cref{lemma_Bergelsonintersectivityoriginal} to find $L\subset\N$ with $d(L)>0$ such that \eqref{eq_lemma_Bergelsonintersectivityoriginal} holds for every finite subset $F\subset L$.
Let $H:\N\to\N$ satisfy $H(N)\to\infty$ and $H(N)/N\to0$ as $N\to\infty$.

    We recursively construct a sequence $B_0\subset B_1\subset\cdots$ of finite subsets of $L$, a sequence $C_0\subset C_1\subset\cdots$ of finite subsets of $\N_0$ and a sequence $N_0\leq N_1\leq\cdots$ of natural numbers as follows.
    Let $B_0\subset L$ be an arbitrary finite set, and set $C_0:=\emptyset$ and $N_0=1$. For each $i\in\N$, let
    \[
        A_i:=\bigcap_{b\in B_{i-1}}A-b.
    \]
    We then choose $N_i\in\N$ larger than $N_{i-1}$ satisfying both
    \[|A_i\cap(N_{i-1},N_i]|\geq H(2N_i),\qquad \text{ and }\qquad\frac{|L\cap[N_i,2N_i]|}{N_i}>\frac{d(L)}2.\]
    Such $N_i$ can be found because on the one hand $\bar d(A_i)>0$ (because $B_{i-1}\subset L$) so that

      \[\limsup_{N\to\infty}\frac{|A_i\cap(N_{i-1},N]|}{H(2N)}
    =\limsup_{N\to\infty}\frac{|A_i\cap[N]|}{H(2N)}
    =
    \frac12\limsup_{N\to\infty}\frac{|A_i\cap[N]|}{N}\cdot\frac{2N}{H(2N)}=\infty,\]
    and on the other hand $d(L)>0$, and hence
    \[\frac{|L\cap[N,2N]|}N=\frac{|L\cap[2N]|}N-\frac{|L\cap[N]|}N\to 2d(L)-d(L)>\frac{d(L)}2\quad\text{ as }N\to\infty.\]
    Setting $C_i=C_{i-1}\cup \big(A_i\cap(N_{i-1},N_i]\big)$ and $B_i=B_{i-1}\cup\big(L\cap[N_i,2N_i]\big)$ completes the recurrence loop.

    We take $B=\bigcup B_i$ and $C=\bigcup C_i$.
    For each $i\in\N$ we have
    \[\frac{|B\cap[2N_i]|}{2N_i}\geq\frac{|B_i|}{2N_i}\geq d(L)/4\qquad\text{ and }\qquad\frac{|C\cap[2N_i]|}{H(2N_i)}\geq\frac{|C_i|}{H(2N_i)}\geq1.\]
    Together, these imply that \eqref{eq_thm:B_less_than_C3} holds, and it remains to prove that $B\triplus C\subset A$.

    Let $b\in B$ and $c\in C$ with $b<c$.
    Let $i\in\N$ be the first index with $c\in C_i$.
    Then $c\leq N_i$ and hence $b<N_i$, which implies that $b\in B_{i-1}$.
    As $c\in C_i\setminus C_{i-1}$ we must have $c\in A_i\subset A-b$. In other words, $b+c\in A$, showing that $B\triplus C\subset A$ as required.
    \end{proof}

\begin{remark}
    A variation of this proof allows one to derive a quantitative strengthening of the fact that any set $A\subset\N$ with $d^*(A)>0$ contains an infinite restricted sumset $B\triplus C$.
    Namely: given a set $A\subset\N$ with $d^*(A)>0$, if  $H:\N\to\N$ satisfies $H(N)\to\infty$ and $H(N)/N\to0$, then there exist sets $B,C\subset\N$ with $B\triplus C\subset A$ and a F\o lner sequence $\Phi$ such that
    \[\limsup_{N\to\infty}\min\left(\frac{|B\cap\Phi_N|}{|\Phi_N|},\frac{|C\cap\Phi_N|}{H(|\Phi_N|)}\right)>0.\]
    Indeed, $d^*(A)>0$ implies that $d_\Psi(A)>0$ where $\Psi$ is a sequence of intervals, say $\Psi_N=[a_N,a_N+M_N]$.
    One can then take $\Phi_N=[a_N,a_N+2M_N]$ and the proof carries effortlessly to this case, so the details are left to the reader.
\end{remark}

\section{Proof of \texorpdfstring{\cref{prop_Hostsexample}}{Proposition \ref{prop_Hostsexample}}}
We will adapt a construction by Host \cite{Host19}.
In what follows, a \emph{uniquely ergodic system} is a triple $(X,\mu,T)$ where $X$ is a compact metric space, $T:X\to X$ is a homeomorphism and $\mu$ is the unique Borel probability measure on $X$ invariant under $T$, in the sense that $\mu(T^{-1}B)=\mu(B)$ for every Borel set $B\subset X$.

We will need the following fact.
\begin{lemma}\label{lemma_densityuniquelyergodic}
    Let $(X,\mu,T)$ be a uniquely ergodic system, let $E\subset X$ be open and let $a\in X$.
    Then $d_*(\{n\in\N:T^na\in E\})\geq\mu(E)$.
\end{lemma}

\begin{proof}
    By Urysohn's lemma there are continuous functions $f_1\leq f_2\leq\cdots$ on $X$ such that $f_k(x)\to1_E(x)$ as $k\to\infty$ for each $x\in X$ (for instance one may take $f_k(x):= \min\big(1,d_X(x,E^c)\big)^{1/k}$).
    By the monotone convergence theorem
    $$\mu(E)=\lim_{k\to\infty}\int_Xf_k\d\mu.$$
    Let $A:=\{n\in\N:T^na\in E\}$.
    The uniform ergodic theorem for uniquely ergodic systems (see, e.g., \cite[Theorem 6.19]{Walters82}) gives that
    \begin{equation*}
        \int_Xf_k\d\mu=\lim_{N-M\to\infty}\frac1{N-M}\sum_{n=M}^Nf_k(T^na)
    \leq
    \liminf_{N-M\to\infty}\frac1{N-M}\sum_{n=M}^N1_A(n)
    =
    d_*(A).
    \end{equation*}
\end{proof}

\begin{proof}[Proof of \cref{prop_Hostsexample}]
Let $(X,\mu,T)$ be a uniquely ergodic system that is strong mixing (for instance, the time 1 map of the classical horocycle flow on a compact manifold).
Let $E,E'\subset X$ be open disjoint sets with positive measure.
Let $a\in X$ be arbitrary and consider $A:=\{n\in\N:T^na\in E\}$.
\cref{lemma_densityuniquelyergodic} implies that $d_*(A)>0$ and hence $A$ is a syndetic set.

Suppose $B\triplus C\subset A$ for infinite sets $B,C\subset\N$.
Let $K_M:=\overline{\{T^na:n\in C, n>M\}}$.
Using \cref{lemma_densityuniquelyergodic} on $X\setminus K_M$, it follows that
\begin{equation*}
    \mu(K_M)\geq d^*(C\setminus[M])=d^*(C).
\end{equation*}

Therefore $K:=\bigcap K_M$ has also $\mu(K)\geq d^*(C)$.

Suppose, for a contradiction, that $d^*(C)>0$.
Then $\mu(K)>0$ and since the system is mixing and $B$ is infinite we can find $b\in B$ such that $\mu(E'\cap T^{-b}K)>0$.
This implies that $\mu(E'\cap T^{-b}K_b)>0$ and hence that there exists $c\in C\setminus[b]$ such that $T^{b+c}a\in E'$. This contradicts the assumption that $E\cap E'=\emptyset$ and $b+c\in A$.
\end{proof}

\section{Proof of \texorpdfstring{\cref{thm_randomexample}}{Theorem \ref{thm_randomexample}}}
\subsection{The symmetric case \texorpdfstring{$B\oplus B$}{B ⊕ B}}
We begin by proving the following more precise form of the symmetric version of \Cref{thm_randomexample}.

\begin{proposition}\label{prop:upper_bound}
    There exists a set $A\subset \N$ such that for all $n\in \N$, either $2n\in A$ or $2n+1\in A$ and whenever $B\subset \N$ is such that $B\oplus B\subset A-t$ for some $t\in\Z$, then for all but finitely many $N\in \N$,
        \begin{equation*}
            \abs{B\cap [N]} \leq 801\log(N).
        \end{equation*}
\end{proposition}

Our proof of \cref{prop:upper_bound} follows closely the argument in \cite{Green05} where a similar result is proved for subsets of finite abelian groups but without the syndeticity bound.
For $N\in \N$, let $s_k^m(N)$ be the number of sets $X\subset [N]$ of size $k$ such that $\abs{X\oplus X}=m$.
We trivially have $s_k^m(N)\leq N^k$, but we will need stronger bounds for $m\ll k^2$.

Proposition 23 in \cite{Green05} yields estimates for the number $s_k^m(\Z/N\Z)$ of sets $X\subset\Z/N\Z$ of size $k$ with $|X\oplus X|=m$.
    Embedding $[N]\subset\Z/(2N)\Z$ in the obvious manner to avoid wraparound issues when computing the sumset we see that $s_k^m(N) \leq s_k^m(\Z/2N\Z)$. Hence we derive the following bounds.

\begin{proposition}[{cf. \cite[Proposition 23]{Green05}}]
    For all $m$ and $k$,
    \begin{equation}\label{eq:green_bound_basic}
        s_k^m(N) \leq (2N)^{1+\frac{4m}{k}}k^{4k}.
    \end{equation}
    Furthermore, if $m\leq k^{31/30}/2$, then
    \begin{equation}\label{eq:green_bound_refined}
        s_k^m(N) \leq (2N)^{1+\frac{4m}{k}}\left(\frac{2em}{k}\right)^k\exp(k^{31/32}).
    \end{equation}
\end{proposition}

The main estimate needed for the proof of \cref{prop:upper_bound} is the following corollary.
\begin{corollary}\label{cor_weightedsum}
For sufficiently large $N$ and $k=100\log(2N)$, we have
\begin{equation*}
    \sum_{m\geq 7k} s_{k}^m(N) 2^{-m}\ll\frac1{N^2}.
\end{equation*}
\end{corollary}
\begin{proof}
    Let $T:=(\log N)^{31/30}/2$ and split the sum
    \begin{equation*}
        \sum_{m>7k} s_k^m(N) 2^{-m}=\sum_{7k<m\leq T} s_k^m(N) 2^{-m}+\sum_{m>T} s_k^m(N) 2^{-m}.
    \end{equation*}
    By \eqref{eq:green_bound_basic}, the second term can be bounded as
     \begin{align*}
        \sum_{m>T}(2N)^{1+\frac{4m}{k}}k^{4k} 2^{-m}
        &=\sum_{m>T} \exp\left(\frac{k+4m}{k}\log(2N) + 4k\log k- m\log2\right)\end{align*}
        Since $k=100\log(2N)$, and hence $T>k^{61/60}$ (for large $N$), the exponent equals
        $$\frac{k+4m}{k}\log(2N) + 4k\log k- m\log2= m\left(\frac1{25}+o_{N\to\infty}(1)-\log2\right).$$
        In particular, since $1/25<\log 2$ and $T=(\log N)^{31/30}/2$ we get
        \begin{align*}\sum_{m>T}N^{1+\frac{4m}{k}}k^{4k} 2^{-m}
        &\ll \exp\big(-T\big)\ll1/N^2.
    \end{align*}

    For the regime $m\leq T$, we apply the more sophisticated bound \eqref{eq:green_bound_refined}, which gives
    \begin{align*}
        \sum_{m=7k}^{T} s_k^m(N) 2^{-m}
        &\leq
        \sum_{m=7k}^{T} (2N)^{1+\frac{4m}{k}}\left(\frac{2em}{k}\right)^k\exp(k^{31/32})2^{-m}
        \\&\leq
        \sum_{m=7k}^{T} \exp\left(\frac{k+4m}{100}+k\log(2em/k) + k^{31/32}-m\log 2\right)
        \\&\leq
        \sum_{m=7k}^{T} \exp\left(m\Big(\tfrac{1/7+4}{100}+\tfrac km\log(2em/k) + k^{31/32}/m-\log 2\Big)\right).
        \end{align*}
For any $c<1/7$ we have $\tfrac{1/7+4}{100}+c\log(2e/c) -\log 2<-0.13<0$ and $k^{31/32}/m\to0$ as $N\to\infty$, so for sufficiently large $N$ we can bound the sum by
\[\sum_{m=7k}^{T} s_k^m(N) 2^{-m}
\leq
\sum_{m>7k}\exp(-0.13m)
\ll \exp(-0.13\times 7k)
\ll
N^{-2}.
\]
\end{proof}
To handle the remaining sumsets with $\abs{B\oplus B}<\abs{B}$, we will also make use of the following fact.
\begin{lemma}[{\cite[Corollary 20]{Green05}}]\label{lemma_Greencor20}
    Any $B\subset\N$ with $|B|$ sufficiently large contains a subset $C\subset B$ with $|C|\geq|B|/8$ and $|C\oplus C|\geq 7|C|$.
\end{lemma}

\begin{proof}[Proof of \Cref{prop:upper_bound}]
    We construct $A$ randomly by including for each $n\in \N$ exactly one of $2n$ and $2n+1$ with equal probability and independently of the choice for any other $n$.

    If $A$ contains a sumset $B\oplus B+t$ for some $t\in\Z$ and some $B\subset\N$ with
\[|B\cap[N]|>801\log N\qquad\text{ infinitely often},\]
then after shifting $B$ by $\lfloor t/2\rfloor$ we may assume that $t\in\{0,1\}$ and $B$ satisfies $|B\cap[N]|>800\log(2N)$ for infinitely many $N$.
In view of \cref{lemma_Greencor20}, $B\cap[N]$ contains a subset $C=C_N$ with $|C|\geq 100\log(2N)$ and $|C\oplus C|\geq 7|C|$.
    We claim that the probability of this happening for infinitely many $N$ is zero, so that almost surely $A$ does not contain such a sumset $B\oplus B+t$, finishing the proof.

    It remains to prove the claim.
    For a fixed set $C\subset [N]$, the probability that $A$ contains one of the shifted sumsets $C\oplus C$ or $C\oplus C + 1$ is at most $2^{1-\abs{C\oplus C}}$.
    By a union bound, the probability that there exists a set $C\subset [N]$ of size $k:=100\log(2N)$ with $|C\oplus C|>7|C|$ such that $C\oplus C\subset A$ or $C\oplus C+t\subset A$ is therefore bounded by
    \begin{equation*}
       \sum_{m>7k} s_k^m(N) 2^{1-m}\ll 1/N^{2}
    \end{equation*}
in view of \cref{cor_weightedsum}.

    Since $\sum_{N=1}^\infty 1/N^2$ is finite, we conclude from the Borel-Cantelli lemma that with probability 1, a set $C$ as above exists only for finitely many $N$, proving the claim.
\end{proof}

\subsection{The asymmetric case \texorpdfstring{$B+ C$}{B + C}}
\begin{proposition}\label{prop:upper_bound_BplusC}
    There exists a $2$-syndetic set $A\subset\N$ such that whenever $B+C\subset A$ for some $B, C\subset\N$, then
    \begin{equation*}
        \limsup_{N\to\infty} \min\left(\frac{|B\cap[N]|}{\log^2 N},\frac{|C\cap[N]|}{\log^2 N}\right) <\infty.
    \end{equation*}
\end{proposition}

Following the proof of Proposition 19 in \cite{Green05}, we obtain the following.

\begin{lemma}\label{lemma:expanding-subsets}

Whenever $B,C\subset\N$ and $k:=|B|=|C|$ is sufficiently large, there exist subsets $X\subset B$ and $Y\subset C$ of size at most $2\sqrt{k}$ such that $\abs{X+Y} \geq k/64$.
\end{lemma}

\begin{proof}
Let $p:= k^{-1/2}$ and choose $X\subset B$, and $Y\subset C$ independently by keeping each element with probability $p$.
If $k$ is sufficiently large, then with probability greater than $1/2$, we have (using, e.g., \cite[Corollary 1.10]{Tao_Vu06})
\begin{equation}\label{eq_proof_lemma:expanding-subsets0}
\frac{1}2\sqrt{k}\leq |X|,|Y|\leq 2\sqrt{k}
\end{equation}
From \cite[Corollary 2.10]{Tao_Vu06} we have
\begin{equation}\label{eq_proof_lemma:expanding-subsets1}
     |X+Y| \ge \frac{|X|^2|Y|^2}{E(X,Y)},
\end{equation}
where
\begin{equation*}
E(X,Y) = \big|\{(x,y,x',y')\in X\times Y\times X\times Y: x+y=x'+y'\}\big|
\end{equation*}
is the additive energy between $X$ and $Y$.
Among the solutions $b+c=b'+c'$ with $b,b'\in B, c,c'\in C$, there are $k^2$ diagonal solutions (i.e. with $b=b'$ and $c=c'$) and each of them survives the sampling with probability $p^2$.
There are at most $k^3$ non-diagonal solutions, since $b,c,b'$ determine $c'$, and each of these survives with probability $p^4$.
Hence,
\begin{equation*}
    \mathbb E E(X,Y)\leq k^2p^2+k^3p^4 =2k.
\end{equation*}
Markov's inequality implies that with probability at least $1/2$ we have $E(X,Y)<4k$.
In particular there exist $X,Y$ satisfying both \eqref{eq_proof_lemma:expanding-subsets0} and $E(X,Y)<4k$.
Combining this estimate with \eqref{eq_proof_lemma:expanding-subsets1}, we conclude that for such $X,Y$ we have
\begin{equation*}
    |X+Y|\geq \frac{k^2(1/2)^4}{4k}=\frac{k}{64}.
\end{equation*}
\end{proof}

\begin{proof}[Proof of \Cref{prop:upper_bound_BplusC}]
    We sample $A$ as in the proof of \Cref{prop:upper_bound} and show that the probability that $A\cap [N]$ contains $B+C$ for sets $B$ and $C$ of size $k:=2^{20}\log^2(N)$ is $O(1/N^2)$.

    Fix $N$ and let $\mathcal{P}$ be the set of all pairs $(X,Y)$ of subsets of $[N]$ of size at most $2\sqrt{k}$ such that $\abs{X+Y}\geq k/64$.
    By \Cref{lemma:expanding-subsets}, if $A$ contains $B+C$ for a pair $(B,C)$ of subsets of $[N]$ of size $k$, then $A$ also contains $X+Y$ for a fixed pair $(X,Y)\in \mathcal{P}$. Clearly, the probability that $A$ contains $X+Y$ for any specific such pair is at most $2^{-k/64}$. Furthermore, the size of $\mathcal{P}$ is bounded by $N^{4\sqrt{k}}$.
    Therefore, the probability that $A$ contains $X+Y$ for \emph{any} pair in $\mathcal{P}$ is at most
    \begin{align*}
        2^{-k/64}N^{4 \sqrt{k}} &= \exp\Big( -k\log(2)/64 + 4\sqrt{k}\log N\Big)\\
        &= \exp\Big( -\log^2(N)\big(2^{14}\log(2)- 2^{12}\big)\Big)\\
    \end{align*}
    which is clearly $o(1/N^2)$, as desired. Now, the claim follows once more from the Borel-Cantelli lemma.
\end{proof}

\section{Proof of \texorpdfstring{\cref{thm_syndeticB+B}}{Theorem \ref{thm_syndeticB+B}}}

In this section we prove \Cref{thm_syndeticB+B}, which is a weak converse to \Cref{thm_randomexample}, stating that if $H(N)=o(\log N)$ and $A$ is syndetic, then we can find an $H$-large set $B\subset \N$ such that $B\oplus B$ is contained in the union of two cosets of $A$.

We first need a variation on the intersectivity lemma for syndetic sets.
\begin{lemma}\label{lemma_syndeticintersectivity}
  Let $A\subset\N$ be a syndetic set. Then there exists a syndetic set $L\subset\N$ such that for any finite set $F\subset L$ the intersection $\bigcap_{\ell\in F}(A-\ell)$ has positive upper density.
\end{lemma}
\begin{proof}
  Let $X_0=\{0,1\}^\N$ with the product topology over the discrete topologies on each coordinate, let $T:X_0\to X_0$ be the left shift $T((x_n)_{n\in\N})=(x_{n+1})_{n\in\N}$ and let $a\in X_0$ be the indicator function of $A$.
  Let $X:=\overline{\{T^na:n\in\N\}}$ be the orbit closure of $a$.
  Note that any $x\in X$ is the indicator function of a syndetic set in $\N$.

  For each $N$ let $\mu_N=\frac1N\sum_{n=0}^{N-1}\delta_{T^{n}a}$, where $\delta_x$ denotes the Dirac measure at the point $x$, and let $\mu$ be an accumulation point of $\{\mu_N:N\in\N\}$ in the weak$^*$ topology, which exists by the Banach-Alaoglu Theorem.
  Then $(X,\mu,T)$ is a measure preserving system and the cylinder set $E:=\{x\in X:x(1)=1\}$ is a clopen set with measure $\mu(E)\geq\underline{d}(A)>0$.
  Note that $1_A(n)=1_E(T^{n-1}a)$ for any $n\in\N$; hence for any finite set $F\subset\N$ we have
  \begin{equation}\label{eq_proof_syndeticintersectivity}
      \bar d\left(\bigcap_{\ell\in F}(A-\ell)\right)
      =
      \limsup_{N\to\infty}\int_X\prod_{\ell\in F}T^{\ell}1_E\d\mu_N
      \geq
      \mu\left(\bigcap_{\ell\in F}T^{-\ell}E\right).
  \end{equation}
  Let $y\in X$ be a point in the support of $\mu$ and let $L=\{n\in\N:T^ny\in E\}$, so that $y$ is the indicator function of $L+1$. Since $y\in X$, $L$ is syndetic.
  Whenever $F\subset L$ the intersection $\bigcap_{\ell\in F}T^{-\ell}E$ is an open set containing $y$. Since $y$ is in the support of $\mu$, we conclude that this intersection has positive measure; when combined with \eqref{eq_proof_syndeticintersectivity} this completes the proof.
\end{proof}

\begin{remark}
  The proof can be modified to establish the same conclusion under the weaker assumption that $A$ is only piecewise syndetic. We do not pursue this here as the notion of piecewise syndeticity is not relevant for this paper.
\end{remark}

\begin{proof}[Proof of \cref{thm_syndeticB+B}]
    Let $A\subset\N$ be a syndetic set and let $H:\N\to\N$ be such that $H(N)/\log N\to0$ and $H(N)\to\infty$.
    Use \cref{lemma_syndeticintersectivity} to find a syndetic set $L\subset\N$ such that for every $M\in\N$,
    $$\overline{d}\left(\bigcap_{\ell\in L\cap[M]}A-\ell\right)>0.$$
    Using syndeticity, find $r\in\N$ such that $(A-1)\cup\cdots\cup(A-r)=(L-1)\cup\cdots\cup(L-r)=\N$.
    For each $M$, there exists $t_M\in\{1,\dots,r\}$ such that
    \begin{equation}\label{eq_intersectivitysyndetic1}
        \overline{d}\left((L-t_M)\cap\bigcap_{\ell\in L\cap[M]}(A-\ell)\right)>0.
    \end{equation}
    By the pigeonhole principle, some $t\in\{1,\dots,r\}$ is picked infinitely often as $t_M$, which means (since the intersections are nested) that in \eqref{eq_intersectivitysyndetic1} one can take $t_M=t$ for every $M$.
    Next, we will pick a sequence $(N_n)_{n=0}^\infty$ such that
    \begin{equation*}
        V_n:=[N_{n-1},N_n]\cap(L-t)\cap \bigcap_{\ell\in L\cap[N_{n-1}]}(A-\ell)
    \end{equation*}

    satisfies $\log|V_n|>(r\log r)H(N_n)$ for all $n\geq1$.
    To do this, start with $N_0=0$.
    For each $n\in\N$, let
    $$\delta_n:=\overline{d}\left((L-t)\cap\bigcap_{\ell\in L\cap[N_{n-1}]}(A-\ell)\right)>0 $$
    and then choose $N_n>4/\delta_n^2$ (so that $\tfrac{\delta_n}2N_n\geq\sqrt{N_n}$) such that $|V_n|>\tfrac{\delta_n}2N_n$ and $H(N_n)/\log(N_n)<1/(2r\log r)$.

    We now use a quantitative form of Ramsey's theorem (see \cite[Theorem 1.1]{BBCGHMST24+}) on the complete graph with vertex set $V_n$ and where the edge $\{i,j\}$ is coloured with color $d$ for the least $d\in\{1,\dots,r\}$ satisfying $i+j+d\in A$.
    It follows that there exists a subset $B_n\subset V_n$ with $|B_n|>H(N_n)$ and $d_n\in\{1,\dots,r\}$ such that $B_n\oplus B_n\subset A-d_n$.
    The pigeonhole principle implies that some $t'\in\{1,\dots,r\}$ is picked infinitely many times as $d_n$, so by passing to a subsequence of $(N_n)$ and $(B_n)$ we may assume that $B_n\oplus B_n\subset A-t'$ for all $n$.
    Note that for any $n<m$ we have $B_n+B_m\subset A-t$ since $B_n\subset V_n\subset [N_{m-1}]\cap(L-t)$ and
    \begin{equation*}
        B_m\subset V_m
    \subset
    \bigcap_{\ell\in L\cap[N_{m-1}]}(A-\ell)
    \subset
    \bigcap_{\ell\in B_n}(A-\ell-t).
    \end{equation*}
Letting $B=\bigcup_{n\in\N}B_n$  we conclude that $B\oplus B\subset(A-t)\cup(A-t')$.
\end{proof}
\begin{remark}
    The proof can be modified to yield the following stronger conclusion: Let $\Phi$ be a F\o lner sequence and $H(n)=o(\log N)$.
    Let $A\subset\N$ be such that $d_\Phi((A-1)\cup\cdots\cup(A-r))=1$.
    Then there exist $t,t'\in\{1,\dots,r\}$ and $B\subset\N$ such that $B\oplus B\subset(A-t)\cup(A-t')$ and
    $$\limsup_{N\to\infty}\frac{|B\cap\Phi_N|}{H(|\Phi_N|)}>0.$$
\end{remark}

In the proof of \cref{thm_syndeticB+B} presented above it is plausible that $t=t'$, but since we use Ramsey's theorem to find $t'$ we cannot guarantee it.
An alternative would be to produce directly the arithmetic corollary of Ramsey's theorem we need in a way that can keep track of which shift is used, but it is unclear how to achieve this.

\section{Open Questions}

\Cref{thm:liminf} and \cite[Theorem A]{HernandezHetzel26+} show that the growth of $B$ and $C$ in \Cref{thm_MRR} cannot be bounded from below for all sufficiently large $N$.
On the other hand, \Cref{thm:full_B_plus_C} shows that a modification of the proof of \Cref{thm_MRR} is enough to bound their growth from below for infinitely many $N$.
Taking one more turn, \Cref{thm_mininsidebad} shows that even this is difficult if we want these infinitely many $N$ to coincide for $B$ and $C$.
Note, however, that the assumption on $A$ is much weaker in \Cref{thm_mininsidebad}, where we only assume that the upper density is large, compared to \Cref{thm:liminf}, where we assumed syndeticity. Given these observations, we consider the following question to be the most faithful successor of \Cref{question_KMRR}.

\begin{question}\label{question_mininsidebad}
Is there a function $H:\N\to\N$ such that $H(N)\to\infty$ and any set $A\subset\N$ with $\underline{d}(A)>0$ contains a sumset $B+C$ with
    $$\limsup_{N\to\infty}\min\left(\frac{|B\cap[N]|}{H(N)},\frac{|C\cap[N]|}{H(N)}\right)>0?$$
\end{question}
Recall that by the construction in \cite{DahiaMarcianoSouza26+}, if a function $H$ as above exists, then it must be $O(\log N)$.
An alternative formulation of \cref{question_mininsidebad} is to replace $\underline{d}(A)>0$ with $d_*(A)>0$ (so that $A$ is syndetic).

\Cref{thm_mininsidebad} shows the answer to \cref{question_mininsidebad} would be negative if $\underline{d}(A)>0$ is replaced with $\bar d(A)>0$, and as noticed in \cref{remark_density1/2optimal}, even $\bar d(A)>\delta$ would lead to a negative answer for any $\delta<1/2$.
However, we don't know the answer to the following.
\begin{question}\label{question_mininsidebad2}
Is there a function $H:\N\to\N$ such that $H(N)\to\infty$ and any set $A\subset\N$ with $\overline{d}(A)>1/2$ contains a sumset $B+C$ with
    $$\limsup_{N\to\infty}\min\left(\frac{|B\cap[N]|}{H(N)},\frac{|C\cap[N]|}{H(N)}\right)>0?$$
\end{question}

For any set with $d_*(A)>1/2$ and any $b_1,b_2\in\N$ the intersection $C:=(A-b_1)\cap(A-b_2)$ has $d_*(C)>0$ and hence \eqref{eq_syndeticcounterexample} does not hold even for $H(N)=N$.
This means that in \cref{thm:liminf} one cannot increase $d_*(A)$ above $1/2$, but it is likely that this is possible by allowing $B$ to be larger.
\begin{question}
Is it true that for every function $H\colon \N\rightarrow \N$ such that $H\rightarrow \infty$ and every $\eps>0$ there exists $k\in\N$ and a set $A$ with $d_*(A)=1-\eps$ such that whenever $B+C\subset A$, for sets $B,C\subset\N$ and $|B|=k$ the set $C$ satisfies \eqref{eq_syndeticcounterexample}?
\end{question}
It is also possible that one is able to find $A$ with $d_*(A)=1$ by allowing $B$ to be infinite.

\begin{question}
Is it true that for every function $H\colon \N\rightarrow \N$ such that $H\rightarrow \infty$ there exists a set $A$ with $d_*(A)=1$ such that whenever $B+C\subset A$, for sets $B,C\subset\N$ and $|B|=\infty$ the set $C$ satisfies \eqref{eq_syndeticcounterexample}?

What if we replace $B+C$ with the restricted sumset $B\triplus C$?
\end{question}
Next we ask for a precise colouring version.
The set $A$ produced in the proof of \cref{thm:liminf} is syndetic with maximal gap $2$, which means that there is a 3-colouring of $\N$ (by shifts of $A$) such that in any monochromatic sumset $B+C$ where $|B|=2$ the set $C$ satisfies \eqref{eq_syndeticcounterexample}.

\begin{question}
    Is there a partition $\N=A_1\cup A_2$ so that whenever $A_i$ contains a sumset $B+C$ and $|B|=2$, then $C$ satisfies \eqref{eq_syndeticcounterexample}?
\end{question}

\cref{thm:full_B_plus_C} (and the stronger \cref{thm_fullB+CFolner}) extend \cref{thm_MRR} by finding infinite sumsets $B+C$ in any set $A$ with positive upper density, with $B$ and $C$ individually satisfying \eqref{eq_B+Climsup}.
In \cite{KMRR}, \cref{thm_MRR} is extended to higher order sumsets, and this leads to the following natural question.
\begin{question}\label{question:full_B_plus_C_plus_D}
    Let $H\colon \N\rightarrow \N$ be such that $\lim_{n\rightarrow \infty} H(n)/n=0$, let $A\subset \N$ with $\overline{d}(A)> 0$ and let $k\in\N$.
    Are there sets $B_1,\dots,B_k\subset \N$ such that $B_1+\cdots+B_k\subset A$ and \eqref{eq_B+Climsup} holds for each $X\in\{B_1,\dots,B_k\}$?
\end{question}

Regarding \cref{thm_randomexample}, an obvious question is whether $\log(n)$ (or $\log(n)^2$) can be replaced with faster growing functions.

In view of this result we ask
\begin{question}
    For which functions $H:\N\to\N$ is it true that every syndetic set $A\subset\N$ contains a sumset $B\oplus B+t$ with
       \begin{equation}\label{eq_limsupB+B}
           \limsup_{N\to\infty}\frac{|B\cap[N]|}{H(N)}>0?
       \end{equation}
\end{question}

While \cref{thm_randomexample} produces a set $A$ with $d_*(A)=1/2$, it is not clear that $1/2$ is important here.

\begin{question}
    Is it true that for every $\delta<1$ there exists a set $A\subset\N$ with $d_*(A)\geq\delta$ such that whenever $B\oplus B+t\subset A$ with $t\in\N$, the set $B$ must satisfy \eqref{eq_limsupB+B}?

    What about $\delta=1$?
\end{question}

\Cref{thm_syndeticB+B}, stating that two translates of a syndetic set contain a sumset $B\oplus B$ with a growth condition on $|B\cap[N]|$, immediately suggests the natural question of whether a single shift suffices.

\begin{question}
    Suppose $H:\N\to\N$ satisfies $H(N)/\log N\to0$.
    Does every syndetic set $A\subset\N$ contain a sumset $B\oplus B+t$ for $t\in\N$ and $B\subset\N$ satisfying
    $$\limsup_{N\to\infty}\frac{|B\cap[N]|}{H(N)}>0?$$
\end{question}
If the answer is positive, it makes sense to ask if the same conclusion holds for any set $A\subset\N$ with $\underline{d}(A)>0$.

\bibliographystyle{plain}
\bibliography{refs-joel}
\end{document}